\documentclass[10pt,letterpaper]{amsart}
\usepackage{amsmath,amssymb}
\usepackage[margin=1in,headheight=8pt,headsep=13pt]{geometry}
\usepackage[hidelinks]{hyperref}
\newtheorem{theorem}{Theorem}[section]
\newtheorem{lemma}[theorem]{Lemma}
\newcommand{\R}{\mathbb R}
\newcommand{\M}{\mathcal M}
\newcommand{\N}{\mathcal N}
\newcommand{\one}{\mathbf1}
\newcommand{\supp}{\operatorname{supp}}
\newcommand{\esssup}{\operatorname*{ess\,sup}}
\title[Noncommutative Bochner--Riesz means]{Noncommutative Bochner--Riesz Means for Anharmonic Oscillators}
\author{Dashan Fan}
\address{Department of Mathematical Sciences, University of Wisconsin--Milwaukee, Milwaukee, WI 53211, USA; and Department of Mathematical Science, Zhejiang Normal University, Jinhua, Zhejiang 321004, China}
\email{fandashan2@zjnu.edu.cn}
\author{Ziyao Liu}
\address{General Education College (Department of Military and Physical Education), Jinhua University of Vocational Technology, Jinhua, Zhejiang 321017, China}
\email{zyliu0604@163.com}
\thanks{Ziyao Liu is the corresponding author.}
\begin{document}
\begin{abstract}
Let $H=-\Delta+P+W\ge0$ on $\R^n$, $n\ge2$, where $P$ is a positive
homogeneous polynomial of degree $2m$ and $W$ is real and measurable with
$|W(x)|\lesssim(1+|x|)^{m-1}$. We prove a uniform weak type $(1,1)$ estimate
at order $(n-1)/2$ for the individual Bochner--Riesz means on functions
with values in a semifinite von Neumann algebra. The proof combines
width-$h$ spectral cluster bounds with a finite Cuculescu decomposition.
The strong $L^1$ bounds are uniform above the critical order and grow
logarithmically at that order. Both thresholds are sharp already for
scalar data, for every potential in this class.
\end{abstract}
\maketitle

\section{Introduction}
Let \(n\ge2\), let \(m\) be a positive integer, and let \(P\) be a real
homogeneous polynomial of degree \(2m\), with \(P(x)>0\) for \(x\ne0\).
We consider the Friedrichs operator
\[
 H=-\Delta+V,\qquad
 V=P+W\ge0,\qquad |W(x)|\le C_W(1+|x|)^{m-1}\quad\text{a.e.},
\]
where \(W\) is real and measurable. Let \((\M,\tau)\) be a von Neumann
algebra with a faithful normal semifinite trace. Set
\[
 \N=L^\infty(\R^n)\bar\otimes\M,\qquad
 \varphi=\int_{\R^n}\otimes\tau,\qquad
 L^p=L^p(\N,\varphi),\qquad L^{1,\infty}=L^{1,\infty}(\N,\varphi).
\]
For \(a\in L^{1,\infty}\) we use
\(\|a\|_{1,\infty}=\sup_{\lambda>0}
\lambda\varphi(\one_{(\lambda,\infty)}(|a|))\).
For \(R>0\) and \(\delta>0\), write
\[
 S_R^\delta=(1-H/R^2)_+^\delta\otimes\mathrm{id}_{\M},
 \qquad \delta_c=(n-1)/2 .
\]
At \(\delta=0\), \(S_R^0=\one_{[0,R^2)}(H)\otimes\mathrm{id}_{\M}\);
the statements also hold with \([0,R^2]\).
Unless otherwise indicated, scalar \(L^p\) spaces below are on \(\R^n\).

Christ and Sogge \cite{ChristSogge} proved the scalar weak $(1,1)$ endpoint
for elliptic spectral Riesz means on closed manifolds. Chen, Li, Ward and
Yan \cite[Theorems~1 and~7]{CLWY} obtained the scalar estimate at
$\delta_c$ for the Hermite operator and for quadratic-type potentials
with derivative bounds. Chen, Hebisch and Sikora \cite{CHS} studied
the one-dimensional model \( -d^2/dx^2+|x| \).

Xu \cite{Xu} proved noncommutative $L^1$
convergence of Hermite means for $\delta>\delta_c$ when $n\ge2$.
Lai \cite{Lai} proved the critical weak $(1,1)$ estimate on quantum tori.
Our estimate is for individual means of confining Schr\"odinger
operators; the potentials may be anharmonic, nonradial and nonsmooth.

In the normalized spectral variable the cluster width is
$h=R^{-1-1/m}$. We transfer the width-$h$ estimate from $P$ to $P+W$,
using that the rescaled perturbation is $O(h)$ on the relevant spectral
subspace. The scalar decomposition of \cite[Lemmas~5--6]{CLWY} then gives
the endpoint: spatial overlap is used within each stopping level, and
the spectral theorem sums the outputs across levels.

\begin{theorem}\label{main}
Let \(H\) be as above.
Then, with constants independent of \(\M\),
\[
 \sup_{R>0}\|S_R^{\delta_c}\|_{L^1\to L^{1,\infty}}<\infty,\qquad
 \|S_R^\delta\|_{L^1\to L^1}\lesssim
 \begin{cases}
   1,&\delta>\delta_c,\\
   1+\log(2+R),&\delta=\delta_c .
 \end{cases}
\]
For each such \(P,W\), both of the following hold already for \(\M=\mathbb C\):
\[
 \|S_R^{\delta_c}\|_{L^1\to L^1}\gtrsim\log R\quad(R\gg1),\qquad
 \sup_{R>0}\|S_R^\delta\|_{L^1\to L^{1,\infty}}=\infty
 \quad(0\le\delta<\delta_c).
\]
\end{theorem}

The weak estimate in Theorem~\ref{main} is for each \(S_R^{\delta_c}\);
no maximal inequality is asserted.

\section{Some lemmas}
A scalar operator \(S\) acts on operator-valued functions through
\(S\otimes\mathrm{id}_{\M}\), denoted again by \(S\). For its kernel \(K_S\), set
\[
 \kappa(S)=\esssup_y\|K_S(\cdot,y)\|_{L^2(\R^n)} .
\]
For positive \(f\in L^1\cap L^\infty\) supported on a cube \(Q\) and constant projections \(p,q\in\M\),
\begin{equation}\label{column}
 \|S(pfq)\|_2^2
 \le \kappa(S)^2
       \left\|\int_Q qf(y)q\,dy\right\|_{\M}
       \int_Q\tau(pf(y)p)\,dy.
\end{equation}
Indeed, on a faithful Hilbert space representation \(\mathcal H\), factor
\(S(pfq)(x)=A_x B\), where
\[
 Bv(y)=f(y)^{1/2}qv,\qquad
 A_x g=\int_Q K_S(x,y)pf(y)^{1/2}g(y)\,dy .
\]
Thus, with operator inequalities on \(\mathcal H\),
\[
 B^*B=\int_Q qf(y)q\,dy,\qquad
 A_xBB^*A_x^*
 \le \|B\|^2\int_Q |K_S(x,y)|^2pf(y)p\,dy .
\]
By Fubini, $\int_Q |K_S(x,y)|^2\,dy<\infty$ for a.e.\ $x$. Taking the trace and integrating in \(x\) gives \eqref{column}. Applying the same factorization
to \(\overline{K_S}\) and \(qfp=(pfq)^*\) interchanges \(p\) and \(q\)
in the bound.

\begin{lemma}\label{transfer}
Let \(A\) be self-adjoint on scalar \(L^2(\R^n)\), \(b\) a bounded
Borel multiplier, and \(N\ge1\). Assume the following decompositions
into bounded Borel multipliers.
\begin{enumerate}
\item For \(1\le j<N\), \(b=m_j+\eta_j n_j\). Both \(m_j(A)\) and
\(n_j(A)\) have propagation radius at most \(C2^{-j}\), and
\[
 \kappa(n_j(A))\le C2^{jn/2},\qquad
 \sup_s\sum_{1\le j<N}|\eta_j(s)|^2\le C.
\]
\item \(b=\theta_N n_N\), where \(\|\theta_N\|_\infty\le C\), and
\(n_N(A)\) satisfies the same propagation and column bounds at \(j=N\).
\item \(b=m_0+e_0\), where \(m_0(A)\) has propagation radius at most \(C\)
and \(\esssup_y\int|K_{e_0(A)}(x,y)|\,dx\le C\).
\end{enumerate}
Then \(b(A)\otimes\mathrm{id}_\M\) is of weak type \((1,1)\), with
constant depending only on \(n\), \(C\) and \(\|b\|_\infty\).
\end{lemma}

\begin{proof}
We first take positive simple \(f\in L^1\cap L^2\) of bounded support.
For \(\lambda>0\), let \(f_j\) be the dyadic averages at side length
\(2^{-j}\). In the corner \(q_{j-1}\M q_{j-1}\), let \(q_j\) be the
spectral projection of \(q_{j-1}f_jq_{j-1}\) for \([0,\lambda]\), with
\(q_{-1}=1\). Put \(p_j=q_{j-1}-q_j\). This is the finite Cuculescu construction \cite{Cuc}; see
\cite[\S~3]{Parcet} for the corresponding noncommutative
Calder\'on--Zygmund decomposition. In particular,
\[
 q_j f_jq_j\le\lambda q_j,\qquad p_j f_j q_j=0,\qquad
 \lambda\sum_{j=0}^N\varphi(p_j)
 \le\sum_{j=0}^N\varphi(p_j f)=\varphi((1-q_N)f)\le\|f\|_1 .
\]
For \(j\ge1\), \(f_j\le2^nf_{j-1}\), so
\(q_{j-1}f_jq_{j-1}\le2^n\lambda q_{j-1}\).
For \(Q\) of side \(2^{-j}\), write \(p_Q=p_j|_Q\), \(q_Q=q_j|_Q\), and put
\[
 b_Q=\one_Q\bigl[p_Q(f-f_j)p_Q+p_Qf q_Q+q_Qf p_Q\bigr],\qquad
 M_Q=\int_Q\tau(p_Q f(y)p_Q)\,dy.
\]
With \(b_0=f-q_0fq_0\), telescoping gives
\[
 f=g+b_0+\sum_{j=1}^N\sum_Q b_Q+r,\qquad
 g=q_Nf_Nq_N+\sum_{j=1}^N p_j f_j p_j,\qquad
 r=q_N(f-f_N)q_N .
\]
The projections \(q_N,p_1,\ldots,p_N\) are pairwise orthogonal. Hence
\[
 0\le g\le2^n\lambda,\qquad
 \|g\|_1=\varphi(q_0 f q_0)\le\|f\|_1,\qquad
 \|b_0\|_1\le2\|f\|_1 .
\]

Take a fixed \(c\) larger than required by the propagation radii, and set
\[
 z=1-\bigvee_{0\le j\le N}\ \bigvee_{\ell(Q)=2^{-j}}\one_{cQ}p_Q,
 \qquad
 \varphi(1-z)\le c^n\sum_{j=0}^N\varphi(p_j)
 \lesssim \lambda^{-1}\|f\|_1 .
\]
Here \(\ell(Q)\) is the side length and \(Q\) ranges over dyadic cubes.
Since \(z\one_{cQ}p_Q=0\), propagation gives
\(z[m_j(A)b_Q]z=0\) for \(1\le j<N\).
For \(j=0\) use \(b_0=p_0f+q_0fp_0\) cube by cube to obtain
\(z[m_0(A)b_0]z=0\).

By \eqref{column}, the two off-diagonal pieces of \(b_Q\) have
squared \(L^2\) output norm \(\lesssim\lambda M_Q\).
For the diagonal terms on \(Q\), use
\[
 \left\|\int_Q p_Q f(y)p_Q\,dy\right\|_{\M}
 =|Q|\|p_Q f_j p_Q\|_{\M}\le2^n\lambda |Q|.
\]
Here \(\kappa(n_j(A))^2|Q|\lesssim1\) at every scale.
The same argument gives
\(\|n_N(A)(\one_Qr)\|_2^2\lesssim\lambda\int_Q\tau(q_Nfq_N)\).
Propagation gives bounded overlap at each level. Thus
\[
 v_j=\sum_Qn_j(A)b_Q,\qquad
 \sum_{j=1}^N\|v_j\|_2^2+\|n_N(A)r\|_2^2\lesssim\lambda\|f\|_1.
\]
The cube sums converge in \(L^2\) by the same estimates on tails.
The spectral theorem gives the estimate across levels:
\begin{equation}\label{row}
 \left\|\sum_{1\le j<N}\eta_j(A)v_j\right\|_2^2
 \le \sup_s\sum_{1\le j<N}|\eta_j(s)|^2
       \sum_{1\le j<N}\|v_j\|_2^2 .
\end{equation}
Indeed, for \(w\in L^2\) the squared norm of the adjoint row is
\[
 \sum_j\|\overline{\eta_j}(A)w\|_2^2
 =\int_{\R}\sum_j|\eta_j(s)|^2\,d\langle E_A(s)w,w\rangle .
\]

The surviving terms satisfy
\[
 \|\theta_N(A)(v_N+n_N(A)r)\|_2^2+\|b(A)g\|_2^2
 \lesssim\lambda\|f\|_1,\qquad
 \|e_0(A)b_0\|_1\lesssim\|f\|_1 .
\]
Intersect \(z\) with the right spectral projections on which each of
these surviving terms and the term in \eqref{row} have norm at most
\(\lambda\). Chebyshev's inequality gives a projection \(p\) with
\[
 \|p\,b(A)f\,p\|_\infty\lesssim\lambda,\qquad
 \varphi(1-p)\lesssim\lambda^{-1}\|f\|_1 .
\]
Put \(T=b(A)f\), \(r_0=\operatorname{supp}|(1-p)Tp|\) and
\(e=p\wedge(1-r_0)\). Polar decomposition gives
\[
 \varphi(r_0)\le\varphi(1-p),\qquad Te=pTp\,e,\qquad
 \|Te\|_\infty\lesssim\lambda,\quad
 \varphi(1-e)\le 2\varphi(1-p).
\]
For \(C'\lambda>\|Te\|_\infty\), put \(u=\one_{(C'\lambda,\infty)}(|T|)\).
Then \(u\wedge e=0\), so the right support of \((1-e)u\) is \(u\) and
\(\varphi(u)\le\varphi(1-e)\). Consequently,
\[
 \lambda\varphi\bigl(\one_{(C'\lambda,\infty)}(|T|)\bigr)
 \le\lambda\varphi(1-e)\lesssim\|f\|_1
\]
for a fixed \(C'\). Decomposition into four positive
parts and the distribution triangle inequality extend it to arbitrary
inputs in \(L^1\cap L^2\). Density and completeness in measure give
the \(L^1\) extension.
\end{proof}

We next record the semiclassical estimates used in the proof.
For \(R\ge1\) let \(h=R^{-1-1/m}\) and
\(U_R f(x)=R^{n/(2m)}f(R^{1/m}x)\). Then
\[
 B_h=U_R(R^{-2}H)U_R^{-1}=-h^2\Delta+V_h,\qquad
 V_h=P+W_h,\qquad W_h(x)=R^{-2}W(R^{1/m}x).
\]
Write \(L_h=-h^2\Delta+P\) for the unperturbed operator. Uniformly for
\(0<h\le1\),
\begin{equation}\label{growth}
 |W_h|\lesssim h(1+P)^{1/2},\qquad 1+P\lesssim1+V_h,\qquad
 V_h\ge P/2-C .
\end{equation}
Indeed \(R^{-2+(m-1)/m}=h\), and \(P\asymp |x|^{2m}\).
Both \(\|U_Rf\|_1=R^{-n/(2m)}\|f\|_1\) and
\(\|U_Rf\|_{1,\infty}=R^{-n/(2m)}\|f\|_{1,\infty}\) hold.

\begin{lemma}\label{resolvent}
For \(M>n/(4m)\), \(\sup_{0<h\le1}\|(1+B_h)^{-M}\|_{2\to1}<\infty\).
\end{lemma}
\begin{proof}
Set \(U=(1+B_h)^{-M}\) and \(u_a=\one_{|x|\le a}\).
Positivity, duality and monotone convergence give
\[
 \|U\|_{2\to1}^2=\sup_a\|Uu_a\|_2^2
   =\frac1{\Gamma(2M)}\int_0^\infty
        t^{2M-1}e^{-t}\int_{\R^n}(e^{-tB_h}1)(x)\,dx\,dt .
\]
For standard Brownian motion \(Z_s\), the Feynman--Kac formula
\cite{Simon} and Jensen's inequality give
\[
 e^{-\int_0^t V_h(x+\sqrt{2}h Z_s)\,ds}
 \le t^{-1}\int_0^t e^{-t V_h(x+\sqrt{2}h Z_s)}\,ds.
\]
Integrating in \(x\) and taking expectations bounds the inner integral
by \(\int e^{-tV_h}\). By \eqref{growth} it is \(O(t^{-n/(2m)})\)
for \(0<t\le1\). For \(t\ge1\) use \(V_h\ge0\) and the estimate
at \(t=1\). This proves the lemma.
\end{proof}

\begin{lemma}\label{cluster}
For \(J\) of length \(O(h)\) in a fixed sufficiently small neighborhood
of \(1\), let \(E_J(B)=\one_J(B)\). Then
\[
 \|E_J(B_h)\|_{L^2(\R^n)\to L^\infty(\R^n)}\lesssim h^{(1-n)/2}.
\]
\end{lemma}
\begin{proof}
For \(L_h\), apply Nguyen's \(q=\infty\) estimate
\cite[Theorem~7.2]{Nguyen} to the density matrix \(|v\rangle\langle v|\):
\[
 \big\||E_J(L_h)v|^2\big\|_\infty\lesssim h^{1-n}\|v\|_2^2 .
\]
The constants are uniform near energy \(1\), since \(P\asymp |x|^{2m}\)
and \(x\cdot\nabla P(x)=2mP(x)\) on the positive levels. A window of
length \(O(h)\) is covered by a bounded number of the theorem's windows.

By \eqref{growth},
\(\|W_h u\|_2\lesssim h\|(1+L_h)^{1/2}u\|_2\);
hence \(W_h\) is infinitesimally \(L_h\)-bounded. Kato--Rellich identifies the operator sum with the form realization and gives \(D(B_h)=D(L_h)\). Set \(E=E_J(B_h)\). Then
\[
 \|W_hE\|_{2\to2}\lesssim h,\qquad
 \|E_I(L_h)E\|_{2\to2}\lesssim h/g
\]
when the intervals \(I,J\) are ordered and separated by \(g>0\).
The first estimate follows from \(1+P\lesssim1+V_h\) and the form
inequality \(V_h\le B_h\). For the second, \(X=E_I(L_h)E\), between
the two spectral ranges, solves
\[
 L_{h,I}X-XB_{h,J}=-E_I(L_h)W_hE .
\]
For \(I\) above \(J\) and \(c\) in the gap, this gives
\[
 X=-\int_0^\infty e^{-t(L_{h,I}-c)}E_I(L_h)W_hE\,
                       e^{t(B_{h,J}-c)}\,dt,\qquad
 \|X\|\lesssim h\int_0^\infty e^{-gt}\,dt=\frac{h}{g}.
\] For \(I\) below \(J\) reverse the signs in
both exponents and the sign of the integral. The identity first holds
on domain vectors; the norm estimate extends it to the spectral ranges.

For \(L_h\)-energies within \(O(h)\) of \(J\), apply the cluster bound
directly to \(e^{-L_h}E_I(L_h)E\). On dyadic bands \(I_k\) at distance
\(\asymp2^kh\) and length \(O(2^kh)\), inside a fixed neighborhood of \(1\),
orthogonality of width-\(h\) slices gives
\[
 \|e^{-L_h}E_{I_k}(L_h)\|_{2\to\infty}
     \lesssim 2^{k/2}h^{(1-n)/2},\qquad
 \|e^{-L_h}E_{I_k}(L_h)E\|_{2\to\infty}
     \lesssim 2^{-k/2}h^{(1-n)/2}.
\]
On the two outer intervals use Gaussian heat smoothing and a gap
bounded below to obtain \(O(h^{1-n/2})\).
Summation gives \(\|e^{-L_h}E\|_{2\to\infty}\lesssim h^{(1-n)/2}\).

To replace \(e^{-L_h}\) by \(e^{-B_h}\), the two estimates needed in
Duhamel's formula are
\begin{align*}
 \|W_h e^{-tL_h}\|_{2\to2}&\lesssim h(1+t^{-1/2}), &&0<t\le1/2,\\
 \|W_h e^{-tL_h}\|_{2\to\infty}&\lesssim h^{1-n/2}, &&1/2\le t\le1 .
\end{align*}
The first follows from the form bound. For the second, the squared
evaluation norm of \(e^{-tL_h}\) is \(K_{e^{-2tL_h}}(x,x)\).
For \(|x|\ge1\), the Brownian bridge representation gives
\[
 K_{e^{-sL_h}}(x,x)\lesssim h^{-n}
       \big(e^{-c|x|^{2m}}+e^{-c|x|^2/h^2}\big),\qquad 1\le s\le2.
\]
On bridges staying within \(|x|/2\) of \(x\), use \(P\gtrsim|x|^{2m}\).
The complementary probability is bounded by the second exponential,
by the reflection bound applied to
\(\sqrt2h(Z_u-(u/s)Z_s)\), \(0\le u\le s\).
For \(|x|<1\) use Gaussian domination. Multiplying the square root
of the diagonal bound by \(|W_h(x)|\) proves the estimate.

On the common domain,
\[
 e^{-B_h}-e^{-L_h}=-\int_0^1 e^{-(1-t)B_h}W_h e^{-tL_h}\,dt .
\]
The integrable \(L^2\) estimate at zero permits extension to \(L^2\).
Gaussian smoothing on the first half and \(L^\infty\) contractivity on
the second give
\[
 \|e^{-B_h}-e^{-L_h}\|_{2\to\infty}
 \lesssim h^{-n/2}\int_0^{1/2}h(1+t^{-1/2})\,dt
       +\int_{1/2}^1 h^{1-n/2}\,dt
 \lesssim h^{1-n/2}.
\]
The output estimate is obtained by testing against \(L^1\cap L^2\).
Finally \(E=e^{-B_h}Ee^{B_h}E\) and \(\|e^{B_h}E\|_{2\to2}\lesssim1\).
\end{proof}

Let \(A_h=\sqrt{B_h}\). The potential \(V_h\) is locally bounded and
confining. Let \((\lambda_\ell,\phi_\ell)\) be the eigenvalues and an
orthonormal eigenbasis of \(B_h\), with bounded eigenfunctions by heat
smoothing. Write
\[
 \mu_y=\sum_\ell|\phi_\ell(y)|^2\,\delta_{\sqrt{\lambda_\ell}} .
\]
The squared norm of the evaluation functional on the spectral subspace
is the sum of the squared eigenfunctions. Thus, for \(I\subset J_0\)
with \(|I|\lesssim h\), where \(J_0\) is a fixed neighborhood of \(1\),
\[
 \esssup_y\mu_y(I)
 =\|\one_I(A_h)\|_{2\to\infty}^2
 =\|\one_{\{s^2:s\in I\}}(B_h)\|_{2\to\infty}^2
 \lesssim h^{1-n}
\]
by Lemma~\ref{cluster}. Also, for \(a>n/4\),
\begin{equation}\label{gamma}
 \esssup_y\int(1+s^2)^{-2a}\,d\mu_y(s)\lesssim h^{-n}.
\end{equation}
This follows by integrating \(K_{e^{-tB_h}}(y,y)\le(4\pi h^2t)^{-n/2}\)
against \(t^{2a-1}e^{-t}/\Gamma(2a)\).
For a symbol satisfying
\[
 |F_d(s)|\lesssim_L d^\delta(1+d^{-1}|s-1|)^{-L}\quad(s\ge0),
 \qquad h\lesssim d\le1 ,
\]
partition \(J_0\) into width-\(h\) intervals. For any fixed \(M\ge0\),
\begin{equation}\label{columns}
 \esssup_y\int(1+s^2)^{2M}|F_d(s)|^2\,d\mu_y(s)
 \lesssim h^{1-n}d^{2\delta}(1+d/h)+h^{-n}d^{2K}
 \lesssim h^{-n}d^{2\delta+1}.
\end{equation}
For the complementary part use the symbol estimate with \(L\)
large enough that \((1+s^2)^M|F_d(s)|\lesssim d^K(1+s^2)^{-a}\),
then \eqref{gamma}; choose \(2K\ge 2\delta+1\).
By the spectral expansion, the left side is the squared \(L^2\)
column bound for \((1+B_h)^M F_d(A_h)\).

The wave propagator of \(B_h\) has speed \(h\); see \cite[\S~4]{Sikora}
for finite propagation of Schr\"odinger operators. For the locally bounded
nonnegative \(V_h\), this follows by truncating \(V_h\), applying the
bounded-potential wave Duhamel formula, and passing to the strong
resolvent limit of the increasing forms. Thus even multipliers with
Fourier support in \([-a,a]\) have propagation radius \(ha\).

\section{Proof of the main theorem}

\subsection{The weak endpoint}
\begin{proof}
Put \(b(s)=(1-s^2)_+^{\delta_c}\). Choose \(N\) with \(2^{-N}\asymp h\)
for small \(h\). The scalar identities of \cite[Lemmas 5--6]{CLWY},
at radius one, give \(b=a_k+\beta_k c_k\), \(k\ge1\), with even
band-limited \(a_k,c_k\) (Fourier support in \([-C2^k,C2^k]\)),
\[
 \sup_s\sum_{k\ge1}|\beta_k(s)|^2\lesssim1,\qquad
 |c_k(s)|\lesssim_L (2^{-k})^{\delta_c}
      (1+2^k||s|-1|)^{-L}.
\]
At \(k=0\), the identity is \(b=(b+\beta_0)c_0\) with bounded factor
\(b+\beta_0\) and a rapidly decreasing even \(c_0\) whose Fourier support
is bounded. To apply Lemma~\ref{transfer}, set
\[
 k=N-j,\qquad (m_j,\eta_j,n_j)=(a_k,\beta_k,c_k)
 \quad(1\le j<N),\qquad
 n_N=c_0,\quad\theta_N=b+\beta_0 .
\]
By \eqref{columns} and \eqref{gamma},
\[
 \kappa(n_j(A_h))\lesssim (2^{-k}/h)^{n/2}\asymp 2^{jn/2}
 \quad(1\le j<N),\qquad
 \kappa(n_N(A_h))\lesssim h^{-n/2}\asymp 2^{Nn/2}.
\]
The propagation radii are \(O(h2^k)=O(2^{-j})\) for \(j<N\) and
\(O(h)=O(2^{-N})\) at the terminal scale.

At \(j=0\) set \(m_0=a_N\) and \(e_0=\beta_N c_N\).
Its weighted columns for \((1+B_h)^M e_0(A_h)\) are \(O(1)\) by
\eqref{columns} and \(\|\beta_N\|_\infty\lesssim1\).
For \(M>n/(4m)\), Lemma~\ref{resolvent} gives
\[
 \esssup_y\|K_{e_0(A_h)}(\cdot,y)\|_1
 \le \|(1+B_h)^{-M}\|_{2\to1}\,
       \kappa\bigl((1+B_h)^M e_0(A_h)\bigr)\lesssim1 .
\]
Bochner integration against scalar \(L^1\cap L^2\) inputs
identifies the resulting kernel with the spectral operator.
Lemma~\ref{transfer} proves the claimed endpoint for large \(R\).

For bounded \(R\) there are only finitely many relevant eigenfunctions
of \(H=B_1\). These are in \(L^1\) by Lemma~\ref{resolvent} and in
\(L^\infty\) by Gaussian heat smoothing. The finite-rank kernels have
uniformly bounded absolute \(L^1\) columns, since their spectral
coefficients have modulus at most one. An absolute scalar column
bound survives tensoring: use the triangle inequality for the trace
norm inside the kernel integral and then integrate in \(x\).
\end{proof}

\subsection{Strong bounds}
\begin{proof}
Fix \(\delta\ge\delta_c\), and now put \(b_\delta(s)=(1-s^2)_+^\delta\).
Let \(\psi\) be even and Schwartz with \(\widehat\psi=1\) near zero and
\(\supp\widehat\psi\subset[-1,1]\), using
\(\widehat g(t)=\int e^{-its}g(s)\,ds\).
Set \(\psi_d(s)=d^{-1}\psi(s/d)\),
\(M_d=b_\delta*\psi_d\), \(e_d=b_\delta-M_d\).
For \(0<d\le1\), \(s\ge0\), and every \(L>0\),
\begin{equation}\label{ed}
 |e_d(s)|\lesssim_L d^\delta(1+d^{-1}|s-1|)^{-L}.
\end{equation}
Let \(\rho=|s-1|\). For \(\rho\le2d\),
\[
 |e_d(s)|\lesssim d^\delta+
       \int(d+|y|)^\delta|\psi_d(y)|\,dy\lesssim d^\delta.
\]
For \(2d<\rho\le c\), with \(c\) fixed and small, subtract the Taylor
polynomial \(P_{k-1,s}(y)\) of \(b_\delta(s-y)\) at \(y=0\); the moments
\(\int y^j\psi_d(y)\,dy\) vanish for \(j\ge1\), and \(\int\psi_d=1\).
Taylor's formula and Schwartz decay yield
\begin{align*}
 |e_d(s)|&\le
 \int_{|y|\le\rho/2} |b_\delta(s-y)-P_{k-1,s}(y)|\,|\psi_d(y)|\,dy\\
 &\quad+\int_{|y|>\rho/2}
 \left[(\rho+|y|)^\delta+\sum_{j<k}\rho^{\delta-j}|y|^j\right]
 C_k|\psi_d(y)|\,dy\\
 &\lesssim \rho^{\delta-k}\int |y|^k|\psi_d(y)|\,dy
             +d^k\rho^{\delta-k}
 \lesssim d^k\rho^{\delta-k}.
\end{align*}
On the complement, Taylor's formula on bounded sets and compact
support of \(b_\delta\) at infinity give
\(O_{K,J}(d^K(1+s)^{-J})\) for any \(K,J>0\).
Take \(k>\delta+L\) to obtain \eqref{ed}.

Let \(d_k=2^{-k}\) and \(d_N\asymp h\). Decompose
\[
 b_\delta=M_1+\sum_{k=1}^N(M_{d_k}-M_{d_{k-1}})+e_{d_N}.
\]
The \(k\)-th difference has propagation radius \(O(h/d_k)\);
its symbol is \(e_{d_{k-1}}-e_{d_k}\), so \eqref{columns} yields an
\(L^2\) column norm \(O(h^{-n/2}d_k^{\delta+1/2})\).
Cauchy--Schwarz in the propagation ball gives absolute \(L^1\)
columns \(O(d_k^{\delta-\delta_c})\). For \(M_1\), rapid decay and
\eqref{gamma} give \(O(h^{-n/2})\) for the \(L^2\) column;
propagation radius \(O(h)\) gives \(O(1)\) for its absolute
\(L^1\) column. For \(e_{d_N}\), use the weighted estimate
\eqref{columns} and Lemma~\ref{resolvent} to obtain absolute \(L^1\)
columns \(O(h^{\delta-\delta_c})\). No propagation is used for the
error \(e_{d_N}\). Hence
\[
 \|b_\delta(A_h)\otimes\mathrm{id}_\M\|_{1\to1}
 \lesssim 1+\sum_{k=1}^N d_k^{\delta-\delta_c}+h^{\delta-\delta_c}.
\]
This gives the asserted strong bounds; bounded radii are handled as
in the endpoint proof.

\end{proof}

\subsection{Sharpness}
\begin{proof}
For scalar inputs, let \(D_R f(x)=R^{n/2}f(Rx)\) and \(\mathcal L_0=-\Delta\).
Then
\begin{equation}\label{eq:blowup}
 D_R^{-1}(R^{-2}H)D_R=\mathcal L_R=\mathcal L_0+V_R,
 \qquad V_R(x)=R^{-2m-2}P(x)+R^{-2}W(x/R)\ge0.
\end{equation}
Both \(L^1\) and \(L^{1,\infty}\) norms scale by \(R^{-n/2}\) under \(D_R\).
For every \(\phi\in C_c^\infty(\R^n)\),
\[
 [(\mathcal L_R+1)^{-1}(\mathcal L_0+1)-1]\phi
 =-(\mathcal L_R+1)^{-1}V_R\phi\longrightarrow0
 \quad\text{in }L^2,
\]
since \(V_R\to0\) in \(L^\infty_{\rm loc}\). The resolvents are contractions
and \((\mathcal L_0+1)C_c^\infty\) is dense in \(L^2\).
For \(\delta>0\), continuous functional calculus gives convergence of
\( (1-\mathcal L_R)_+^\delta f\) in \(L^2\) to
\((1-\mathcal L_0)_+^\delta f\). For \(\delta=0\), 
\(\one_{\{1\}}(\mathcal L_0)=0\), since the unit sphere has measure zero.
Strong resolvent convergence therefore gives
\[
 \one_{[0,1)}(\mathcal L_R)f,\quad \one_{[0,1]}(\mathcal L_R)f
 \longrightarrow \one_{[0,1)}(\mathcal L_0)f
 \quad\text{in }L^2 .
\]
On \(L^1\cap L^2\), Fatou along an a.e. convergent subsequence
transfers uniform \(L^1\) or weak \(L^1\) bounds to the Euclidean operator;
in the weak case first use a strictly smaller threshold.

For the convention \(\widehat f(\xi)=\int e^{-ix\cdot\xi}f(x)\,dx\),
the Euclidean convolution kernel, by radial inversion and Sonine's
integral \cite[Eq.~10.22.19]{DLMF}, is
\[
 K_\delta(x)=c_{n,\delta}|x|^{-n/2-\delta}
                  J_{n/2+\delta}(|x|),\qquad c_{n,\delta}\ne0 .
\]
Testing a smooth nonnegative approximate identity would force
\(K_\delta\) into \(L^{1,\infty}\) or \(L^1\), respectively.
With \(\gamma=(n+1)/2+\delta\), the large-argument expansion
\cite[Eq.~10.17.3]{DLMF} gives
\[
 K_\delta(x)=c'_{n,\delta}|x|^{-\gamma}
   \cos\!\left(|x|-\tfrac\pi2(n/2+\delta)-\tfrac\pi4\right)
     +O(|x|^{-\gamma-1}),\qquad c'_{n,\delta}\ne0 .
\]
On each large annulus \(L\le |x|\le2L\), the set where the cosine
has absolute value at least \(1/2\) has measure \(\gtrsim L^n\).
This excludes weak \(L^1\) for \(\delta<\delta_c\) and excludes strong
\(L^1\) for \(\delta\le\delta_c\).

To obtain the logarithmic lower bound at \(\delta=\delta_c\), put
\(b=b_{\delta_c}\) and choose a nonnegative smooth radial \(f\) of
integral one supported in a sufficiently small ball that
\(\widehat f(\omega)>0\) for \(|\omega|=1\).
Take \(T=R^{1/2}\). On the support of \(\cos(t\sqrt{\mathcal L_0})f\) for
\(|t|\le T\), one has \(|x|\lesssim1+T\); by \eqref{eq:blowup},
\[
 \|V_R\|_{L^\infty(|x|\lesssim1+T)}
 \lesssim R^{-2m-2}(1+T)^{2m}
       +R^{-2}\bigl(1+(1+T)/R\bigr)^{m-1}
 \lesssim R^{-2}.
\]
Duhamel's formula, justified on the compact support of the free wave,
and \(\|\sin(u\sqrt{\mathcal L_R})/\sqrt{\mathcal L_R}\|_{2\to2}\le |u|\)
give
\[
 \|[\cos(t\sqrt{\mathcal L_R})-\cos(t\sqrt{\mathcal L_0})]f\|_2
 \lesssim R^{-2}|t|^2\|f\|_2,\qquad |t|\le T .
\]
For \(a=\min(1,\delta_c)\), \(\|b-M_{1/T}\|_\infty\lesssim T^{-a}\).
The Fourier transform of \(M_{1/T}\) is supported on \([-T,T]\) and bounded
by \(\|b\|_1\|\widehat\psi\|_\infty\). Therefore
\begin{align*}
 \|(b(\sqrt{\mathcal L_R})-b(\sqrt{\mathcal L_0}))f\|_2
 &\lesssim (T^{-a}+R^{-2}T^3)\|f\|_2\\
 &\lesssim R^{-a/2}\|f\|_2 .
\end{align*}
For \(0<\varepsilon<a/n\), the difference on \(\{|x|\le R^\varepsilon\}\)
has \(L^1\) norm \(O(R^{n\varepsilon/2-a/2})\).
The preceding kernel expansion and the fixed support of \(f\) give
\[
 (K_{\delta_c}*f)(r\omega)
   =c\,r^{-n}\widehat f(\omega)\cos(r-\theta)+O(r^{-n-1}),
 \qquad r\to\infty,\quad |\omega|=1 ,
\]
where \(c\ne0\), \(\theta=\pi(n/2+\delta_c)/2+\pi/4\).
Indeed, \(|r\omega-y|=r-\omega\cdot y+O(r^{-1})\) uniformly on the
support and \(f\) is even. Integration over the annuli where the
cosine is bounded away from zero gives
\[
 \|b(\sqrt{\mathcal L_R})f\|_1
 \ge \|K_{\delta_c}*f\|_{L^1(|x|\le R^\varepsilon)}-O(1)
 \gtrsim\log R
\]
for large \(R\). Since \(\|f\|_1=1\), dilation gives the lower bound
in Theorem~\ref{main}.

\end{proof}

\section*{Funding}
This work was supported by the National Natural Science Foundation of China
(Nos. 12571109 and 12371105) and the National Key Research and Development
Program of China (No. 2022YFA1005700).

\end{document}